\documentclass[12pt]{amsart}
\usepackage{amsmath,amssymb,amsthm}
\usepackage{hyperref}

\newtheorem{theorem}{Theorem}[section]
\newtheorem{proposition}[theorem]{Proposition}
\newtheorem{lemma}[theorem]{Lemma}
\newtheorem{corollary}[theorem]{Corollary}
\theoremstyle{definition}
\newtheorem{definition}[theorem]{Definition}

\newcommand{\D}{\mathbb D}
\newcommand{\T}{\mathbb T}
\newcommand{\dist}{\operatorname{dist}}

\title[Simultaneous Boundary Interpolation]{Simultaneous Boundary Interpolation for H\"older and Hardy--Sobolev Functions}

\author{Laia Tugores}

\address{Department of Mathematics\\ University of Vigo\\ Ourense, Spain}

\email{laia.francina.tugores@uvigo.gal}



\begin{document}

\begin{abstract}
Dyn'kin proved that a closed set $E\subset\mathbb T$ is an interpolation set for the analytic H\"older class $A^\alpha$, $0<\alpha<1$, or the Hardy--Sobolev space $H^p_1$, $p>1$, if and only if it satisfies the Kotochigov condition (K). For $p\ge 1$ and $1-1/p<\alpha<1$, we prove that the simultaneous interpolation sets are characterized by (K) and the integrability condition
\[
\int_{\mathbb T}\dist(\zeta,E)^{-p(1-\alpha)}\,|d\zeta|<\infty.
\]
We also construct self-similar Cantor sets for which simultaneous interpolation holds if and only if their Hausdorff dimension $d$ satisfies $d<1-p(1-\alpha)$.
\end{abstract}

\maketitle

\section{Introduction and preliminary results}
For $0<\alpha<1$, let $A^\alpha$ denote the class of analytic functions on the unit disk $\D$ that extend H\"older continuously of order $\alpha$ to $\overline\D$, endowed with the usual H\"older norm. For $1\le p<\infty$, let $H^p_1$ denote the Hardy--Sobolev space of analytic functions on $\D$ such that $f'\in H^p$, with $\|f\|_{H^p_1}=|f(0)|+\|f'\|_{H^p}$.

We write $E$ for any nonempty closed subset of $\T$. Let $\Lambda^\alpha(E)$ denote the space of functions $\varphi$ on $E$ such that
\[
\|\varphi\|_{\Lambda^\alpha(E)}=\sup_{\xi\in E}|\varphi(\xi)|+ \sup_{\substack{\xi,\eta\in E\\\xi\ne\eta}} \frac{|\varphi(\xi)-\varphi(\eta)|}{|\xi-\eta|^\alpha}<\infty,
\]
and $W^{1,p}|_E$ the space of restrictions to $E$ of functions in $W^{1,p}(\T)$.

For $p\ge 1$ and $1-1/p<\alpha<1$, neither $A^\alpha$ nor $H^p_1$ is contained in the other. For example, the function $\sum_{n\ge1}2^{-n\alpha}z^{2^n}$ belongs to $A^\alpha$, but its derivative is not in $H^1$, by Paley's lacunary-coefficient inequality. Conversely, $(1-z)^\beta\in H^p_1\setminus A^\alpha$ whenever $1-1/p<\beta<\alpha$.

If $p>1$ and $0<\alpha\le1-1/p$, then $H^p_1\subset A^\alpha$, and hence $(A^\alpha\cap H^p_1)|_E=H^p_1|_E$ for every $E$.

For $z\in\overline{\D}$, let $\rho(z)$ denote the Euclidean distance from $z$ to $E$. Constants may depend on $E$, $\alpha$, and $p$.

\begin{definition}[\cite{Kotochigov}]
$E$ is said to be a K-set if there exists a constant $c>0$ such that for all arcs $I\subset\T$,
\[
\sup\{\rho(\zeta):\zeta\in I\}\ge c|I|,
\]
where $|I|$ denotes the length of $I$.
\end{definition}
If $E$ is a K-set, then, since $\rho$ is 1-Lipschitz, every arc $I$ contains a subarc of length comparable to $|I|$ disjoint from $E$. Hence $|E|=0$ by the Lebesgue density theorem.

Dyn'kin proved that $A^\alpha|_E=\Lambda^\alpha(E)$ for $0<\alpha<1$ and $H^p_1|_E=W^{1,p}|_E$ for $p>1$ precisely when $E$ is a K-set \cite{Dynkin}. It is then natural to consider free interpolation in $A^\alpha\cap H^p_1$ for data in $\Lambda^\alpha(E)$. H\"older continuity allows oscillations of order $|I|^\alpha$ across complementary arcs $I$ of $E$, whereas the Hardy--Sobolev condition imposes an additional summability requirement. Thus, simultaneous interpolation may require stronger geometric conditions on $E$ than interpolation in either space separately.

\begin{definition}
We say that $E$ is a simultaneous boundary interpolation set (S.B.I., for short) if $(A^\alpha\cap H^p_1)|_E=\Lambda^\alpha(E)$.
\end{definition}

For the class $A^m$ ($m\ge 1$) of analytic functions on $\D$ that, together with their derivatives up to order $m$, extend continuously to $\overline\D$, Bruna proved that the boundary interpolation sets are also the K-sets \cite{Bruna}. For a survey of boundary interpolation sets, see \cite{Noell}.

Interpolation in intersections of analytic function spaces has also been studied in \cite{Tugores}, in the setting of interpolating sequences for the Bloch and Hardy spaces.

For $p\ge1$ and $1-1/p<\alpha<1$, we prove that the K-set condition on $E$, together with the integrability of $\dist(\cdot,E)^{-p(1-\alpha)}$ on $\T$, characterizes simultaneous interpolation (Theorem~\ref{thm:main}). For $p>1$ and $0<\alpha\le 1-1/p$, the S.B.I.-sets are precisely the finite sets. We also show that, at the critical dimensional threshold, the upper Minkowski dimension alone does not determine simultaneous interpolation (Proposition~\ref{prop:cantor} and Theorem~\ref{thm:critical}).

\section{Simultaneous interpolation}

\begin{proposition}\label{thm:localized}
Let $0<\alpha<1$ and let $E$ be a {\rm K}-set. Every $\varphi_0\in\Lambda^\alpha(E)$ has an extension $g\in A^\alpha$ with $g|_E=\varphi_0$ and
\begin{itemize}
\item[{\rm (i)}] $|g'(z)|\lesssim\|\varphi_0\|_{\Lambda^\alpha(E)}\rho(z)^{\alpha-1}$, $z\in\D$.

\item[{\rm (ii)}] $\|g\|_{A^\alpha}\lesssim\|\varphi_0\|_{\Lambda^\alpha(E)}$.
\end{itemize}
\end{proposition}

\begin{proof}
Estimate (i) follows from \cite[Lemmas~2.4--2.5 and Remark~4.3]{BrunaTugores}, since the Blaschke factor in that construction is absent when $E\subset\T$. The same construction gives $|g(0)|\lesssim\|\varphi_0\|_{\Lambda^\alpha(E)}$. As $\rho(z)\ge 1-|z|$, the Hardy--Littlewood
characterization yields (ii).
\end{proof}

Note that every S.B.I.-set is a K-set, by $A^\alpha\cap H^p_1\subset A^\alpha$ and \cite[Theorem~1(i)]{Dynkin}.

\begin{lemma}\label{lem:gaps}
Let $E$ be a closed set of measure zero, let $\{I_j\}$ be its complementary arcs, and let $0<\gamma<1$. Then
\[
\int_\T\rho(\zeta)^{-\gamma}\,|d\zeta|\asymp\sum_j|I_j|^{1-\gamma}.
\]
\end{lemma}

\begin{proof}
For $\zeta\in I_j$, $\rho(\zeta)$ is comparable to the shorter arclength distance to the endpoints of
$I_j$. Hence
\[
\int_{I_j}\rho(\zeta)^{-\gamma}\,|d\zeta|\asymp |I_j|^{1-\gamma}.
\]
Summing over $j$ gives the result.
\end{proof}

\begin{proposition}\label{prop:integrability-necessary}
Let $p\ge 1$ and $1-1/p<\alpha<1$. If $E$ is an {\rm S.B.I.}-set, then
\begin{equation}\label{eq:integrability}
\int_\T\rho(\zeta)^{-p(1-\alpha)}\,|d\zeta|<\infty.
\end{equation} 
\end{proposition}

\begin{proof}
Equip $X:=A^\alpha\cap H^p_1$ with the norm $\|f\|_{A^\alpha}+\|f'\|_{H^p}$. Then $X$ is a Banach space. The restriction map from $X$ to $\Lambda^\alpha(E)$  is bounded and, by assumption, onto, so by the open mapping theorem every $\varphi\in\Lambda^\alpha(E)$ has an interpolant $f\in X$ with $\|f'\|_{H^p}\le C\|\varphi\|_{\Lambda^\alpha(E)}$.

Since $E$ is a K-set, $|E|=0$. Let $\{I_j\}$ be its complementary arcs, with endpoints $a_j,b_j$. Since $f'\in H^p$, the boundary function of $f$ is absolutely continuous, and H\"older's inequality gives
\[
|\varphi(b_j)-\varphi(a_j)|^p\le|I_j|^{p-1}\int_{I_j}|f'(\zeta)|^p\,|d\zeta|.
\]
Summing over the disjoint arcs,
\begin{equation}\label{eq:gap-trace}
\sum_j\frac{|\varphi(b_j)-\varphi(a_j)|^p}{|I_j|^{p-1}}\le C\|\varphi\|_{\Lambda^\alpha(E)}^p .
\end{equation}

Let $(\varepsilon_n)_{n\ge0}$ be independent Rademacher signs and
\[
\Phi_\omega(\zeta)=\sum_{n\ge0}2^{-n\alpha}\varepsilon_n\zeta^{2^n}.
\]
Since $|\zeta^{2^n}-\eta^{2^n}|\le\min\{2,2^n|\zeta-\eta|\}$ and $\sum_n2^{-n\alpha}\min\{2,2^nh\}\lesssim h^\alpha$, we have $\|\Phi_\omega|_E\|_{\Lambda^\alpha(E)}\le C_\alpha$ for every $\omega$. On the other hand, for $a=e^{is}$, $b=e^{it}$ with angular distance $h\in(0,\pi]$, Khintchine's inequality gives
\[
\mathbb E|\Phi_\omega(b)-\Phi_\omega(a)|^p\ge c\Bigl(\sum_{n\ge0}2^{-2n\alpha}\sin^2(2^{n-1}h)\Bigr)^{p/2}\ge c\,|b-a|^{\alpha p},
\]
where the last step keeps only the term with $2^nh\in[1,2)$ if $h\le1$, and $n=0$ if $h>1$.

Applying \eqref{eq:gap-trace} to $\varphi=\Phi_\omega|_E$ and using Tonelli's theorem, we obtain
\[
\sum_j\frac{|b_j-a_j|^{\alpha p}}{|I_j|^{p-1}}<\infty.
\]
Since $|b_j-a_j|\asymp|I_j|$ for $|I_j|\le\pi$, and at most one complementary arc is longer, it follows that
\begin{equation}\label{eq:gap-sum}
\sum_j|I_j|^{1-p(1-\alpha)}<\infty.
\end{equation}
Lemma~\ref{lem:gaps} then gives \eqref{eq:integrability}.
\end{proof}

\begin{theorem}\label{thm:main}
Let $p\ge 1$ and $1-1/p<\alpha<1$. Then $E$ is an {\rm S.B.I.}-set if and only if it is a {\rm K}-set and \eqref{eq:integrability} holds.
\end{theorem}

\begin{proof}
By the preceding observation and Proposition~\ref{prop:integrability-necessary}, we only need to prove sufficiency. Given any $\varphi_0\in\Lambda^\alpha(E)$, Proposition~\ref{thm:localized} provides an interpolant $f\in A^\alpha$ satisfying (i) there. Since $\rho(re^{it})\gtrsim\rho(e^{it})$ for $0<r<1$, the integrability condition \eqref{eq:integrability} gives $\|f'\|_{H^p}\lesssim\|\varphi_0\|_{\Lambda^\alpha(E)}$.
\end{proof}

By Lemma~\ref{lem:gaps}, the condition \eqref{eq:integrability} is equivalent, for K-sets, to
\[
\sum_j |I_j|^{1-p(1-\alpha)}<\infty,
\]
where $\{I_j\}$ are the complementary arcs of $E$.

\begin{proposition}
Let $p>1$ and $0<\alpha\le 1-1/p$. Then $E$ is an {\rm S.B.I.}-set if and only if $E$ is finite.
\end{proposition}

\begin{proof}
The proof of Proposition~\ref{prop:integrability-necessary} also gives \eqref{eq:gap-sum} in this range. Since $p(1-\alpha)\ge1$, there can be only finitely many complementary arcs. As $|E|=0$, $E$ must be finite. Conversely, finite sets are S.B.I.-sets by polynomial interpolation.
\end{proof}

Let $E_\tau=\{\zeta\in\T:\rho(\zeta)<\tau\}$. Recall that the upper Minkowski dimension is defined by
\[
\overline{\dim}_M E:=1-\liminf_{\tau\to0^+}\frac{\log|E_\tau|}{\log\tau}.
\]

\begin{corollary}\label{cor:necessary-dimension}
Let $p\ge 1$ and $1-1/p<\alpha<1$. If $E$ is an {\rm S.B.I.}-set, then
\[
|E_\tau|=o(\tau^{p(1-\alpha)})\qquad(\tau\to0^+).
\]
In particular, $\overline{\dim}_M E\le 1-p(1-\alpha)$.
\end{corollary}

\begin{proof}
Put $\gamma=p(1-\alpha)$. By Proposition~\ref{prop:integrability-necessary}, $\rho^{-\gamma}$ is integrable. Since $E_\tau$ decreases to the null set $E$, we have
\[
\tau^{-\gamma}|E_\tau|\le \int_{E_\tau}\rho(\zeta)^{-\gamma}\,|d\zeta|\longrightarrow 0\qquad(\tau\to0^+). \qedhere
\]
\end{proof}

\begin{corollary}\label{cor:main}
Let $p\ge 1$ and $1-1/p<\alpha<1$, and suppose $\overline{\dim}_M E<1-p(1-\alpha)$. Then $E$ is an {\rm S.B.I.}-set if and only if it is a {\rm K}-set.
\end{corollary}

\begin{proof}
Put $\gamma=p(1-\alpha)$ and choose $d'$ such that $\overline{\dim}_M E<d'<1-\gamma$. Then $|E_\tau|\le\tau^{1-d'}$ for sufficiently small $\tau$. By the distribution function formula,
\[
\int_\T\rho(\zeta)^{-\gamma}\,|d\zeta|=\gamma\int_0^\infty\tau^{-\gamma-1}|E_\tau|\,d\tau<\infty.
\]
The conclusion follows from Theorem~\ref{thm:main}.
\end{proof}

\begin{proposition}\label{prop:cantor}
Let $p\ge1$ and $1-1/p<\alpha<1$. Starting from a proper closed arc $I_0\subset\T$, construct a self-similar Cantor set $E_r$ by retaining, at each stage, the two subarcs of relative length $r\in(0,1/2)$ containing the endpoints of each remaining arc. Then $E_r$ is a {\rm K}-set, and it is an {\rm S.B.I.}-set if and only if $d<1-p(1-\alpha)$, where $d=\log 2/\log(1/r)$ is its Hausdorff dimension.
\end{proposition}

\begin{proof}
Let $I$ be an arc with $|I|\le |I_0|$, and let $J$ be its central half. If $J\cap E_r=\varnothing$, then the midpoint of $I$ satisfies $\rho\gtrsim |I|$. Otherwise, choose $x\in J\cap E_r$ and let $n$ be minimal such that $|I_0|r^n\le |I|/4$. Since $x\in J$ and $|I_0|r^n\le |I|/4$, the generation-$n$ arc containing $x$ lies in $I$. By the minimality of $n$, its central gap has length at least $r(1-2r)|I|/4$. Thus $\sup_I\rho\gtrsim |I|$. For larger arcs, the same estimate follows by restricting to a subarc of length $|I_0|$.
Hence $E_r$ is a K-set.

By Theorem~\ref{thm:main}, $E_r$ is an S.B.I.-set if and only if \eqref{eq:integrability} holds. At stage $n$, there are $2^{n-1}$ complementary arcs, each of length $(1-2r)|I_0|r^{n-1}$. By Lemma~\ref{lem:gaps}, with $\gamma=p(1-\alpha)$,
\[
\int_\T\rho(\zeta)^{-\gamma}\,|d\zeta|\asymp 1+\sum_{n\ge1}2^{n-1}r^{n(1-\gamma)},
\]
and the series converges if and only if $2r^{1-\gamma}<1$, that is, $d<1-\gamma$.

Finally, for $\tau\asymp r^n$, the self-similar construction gives $|(E_r)_\tau|\asymp 2^nr^n\asymp\tau^{1-d}$. Hence $\overline{\dim}_M E_r=d$.
\end{proof}

\begin{corollary}
For every $p\ge 1$ and $1-1/p<\alpha<1$, there exist {\rm K}-sets that are not {\rm S.B.I.}-sets.
\end{corollary}

\begin{proof}
Since $d\to1$ as $r\to1/2$, we can choose $r<1/2$ such that $d\ge1-p(1-\alpha)$. By Proposition~\ref{prop:cantor}, the corresponding set $E_r$ is a K-set but not an S.B.I.-set.
\end{proof}

\begin{theorem}\label{thm:critical}
Let $p\ge 1$ and $1-1/p<\alpha<1$. There exist {\rm K}-sets $E_1$ and $E_2$ such that
\[
\overline{\dim}_M E_1=\overline{\dim}_M E_2=1-p(1-\alpha),
\]
where $E_1$ is an S.B.I.-set and $E_2$ is not.
\end{theorem}

\begin{proof}
Put $d=1-p(1-\alpha)$ and choose $q>1/d$. Starting with a proper closed arc of length $L$, we construct a Cantor set $E_1$ by retaining two subarcs of equal length at the endpoints of each remaining arc, so that every generation-$n$ arc has length
\[
\ell_n=L\,2^{-n/d}(n+1)^{-q},\qquad n\ge0.
\]
The ratios $r_n=\ell_n/\ell_{n-1}=2^{-1/d}(n/(n+1))^q$ satisfy
\[
0<r_*:=2^{-1/d-q}\le r_n\le r^*:=2^{-1/d}<\tfrac12,
\]
so the gaps created at stage $n$ have length $h_n=\ell_{n-1}-2\ell_n\asymp\ell_{n-1}$.

The proof of Proposition~\ref{prop:cantor} applies with uniform constants: the lower bound $r_n\ge r_*$ controls the size of the selected generation-$n$ arc,
while $r_n\le r^*<1/2$ ensures that its central gap has length at least $(1-2r^*)\ell_n$.

There are $2^{n-1}$ gaps of length $h_n$ at stage $n$, and $2^{n-1}\ell_{n-1}^d=L^d n^{-qd}$. Hence
\[
\sum_j|I_j|^d\lesssim 1+\sum_{n\ge1}n^{-qd}<\infty.
\]
As $d=1-p(1-\alpha)$, the gap-length criterion following Theorem~\ref{thm:main} shows that $E_1$ is an S.B.I.-set.

Corollary~\ref{cor:necessary-dimension} gives $\overline{\dim}_M E_1\le d$. Conversely, let $\tau_n=2\ell_n$. Each generation-$n$ arc lies in $(E_1)_{\tau_n}$, since its endpoints belong to $E_1$. Hence $|(E_1)_{\tau_n}|\ge 2^n\ell_n$, so
\[
\frac{\log|(E_1)_{\tau_n}|}{\log\tau_n}\le\frac{n\log2+\log\ell_n}{\log(2\ell_n)}\longrightarrow 1-d.
\]
Thus $\overline{\dim}_M E_1\ge d$.

Take $E_2=E_r$ with $r=2^{-1/d}$. By Proposition~\ref{prop:cantor}, $E_2$ is a K-set with $\overline{\dim}_M E_2=d$, but it is not an S.B.I.-set.
\end{proof}

\end{document}